\documentclass[11pt]{amsart}
\usepackage{iftex}
\usepackage[T1]{fontenc}
\ifPDFTeX\usepackage[utf8]{inputenc}\fi
\usepackage{geometry}
\usepackage{amssymb,amsmath,mathtools}
\usepackage{xcolor,enumitem,needspace}
\usepackage{xurl}
\usepackage{tikz}
\usepackage{tikz-cd}
\usepackage[colorlinks=true,citecolor=red,linkcolor=blue,urlcolor=red]{hyperref}
\hypersetup{pdftitle={The Alpha-spectrum of K-unstable Q-Fano varieties in dimension at least three},pdfauthor={Xian Wu, Wentao Zeng}}

\newtheorem{thm}{Theorem}[section]
\newtheorem{lem}[thm]{Lemma}
\newtheorem{prop}[thm]{Proposition}
\newtheorem{coro}[thm]{Corollary}

\newtheorem{ques}[thm]{Question}
\newtheorem{rmk}[thm]{Remark}
\theoremstyle{definition}
\newtheorem{defn}[thm]{Definition}
\numberwithin{equation}{section}

\setlist[enumerate]{label=\textup{(\roman*)},itemsep=6pt}
\AddToHook{env/coro/before}{\Needspace{8\baselineskip}}

\DeclareMathOperator{\lct}{lct}

\DeclareMathOperator{\vol}{vol}

\DeclareMathOperator{\ord}{ord}
\DeclareMathOperator{\mult}{mult}
\DeclareMathOperator{\Supp}{Supp}

\DeclareMathOperator{\qsim}{\sim_{\QQ}}

\DeclareMathOperator{\wt}{wt}
\DeclareMathOperator{\nklt}{Nklt}

\DeclareMathOperator{\divi}{div}
\DeclareMathOperator{\diff}{Diff}

\newcommand{\RR}{\mathbb{R}}
\newcommand{\ZZ}{\mathbb{Z}}
\newcommand{\QQ}{\mathbb{Q}}
\newcommand{\PP}{\mathbb{P}}
\newcommand{\AF}{\mathbb{A}}
\newcommand{\CC}{\mathbb{C}}
\newcommand{\OO}{\mathcal{O}}

\title{The Alpha-spectrum of K-unstable Q-Fano varieties in dimension at least three}

\author{Xian Wu}
\address{School of Mathematical Sciences, Capital Normal University, No. 105 West Third Ring North Road, Haidian District, Beijing 100048, China}
\email{scalarscales@gmail.com}

\author{Wentao Zeng}
\address{School of Mathematical Sciences, Capital Normal University, No. 105 West Third Ring North Road, Haidian District, Beijing 100048, China}
\email{2240502162@cnu.edu.cn}

\date{\today}

\begin{document}
		
\begin{abstract}
	For every integer $n\ge 3$, we prove that the set of values attained by the ordinary global $\alpha$-invariant of K-unstable $\mathbb{Q}$-Fano varieties of dimension $n$ is $\mathbb{Q}\cap (0,\, n/(n+1))$. In particular, this implies that Tian's criterion is sharp for $\mathbb{Q}$-Fano varieties.
\end{abstract}
		
\maketitle
		
\section{Introduction}
		
	We work over the field of complex numbers $\mathbb C$.
	Tian introduced the alpha invariant of a Fano manifold and proved that a Fano manifold $X$ of dimension $n$ with $\alpha(X)>\frac{n}{n+1}$ admits a K\"ahler-Einstein metric \cite{Tia87}. 
	Demailly and Koll\'ar extended Tian's criterion to Fano orbifolds \cite{DK01}.
	In algebraic terms, the alpha invariant of a log pair $(X,\Delta)$, equipped with a big $\QQ$-Cartier divisor $L$ is
	$$
	\alpha(X,\Delta;L)=\inf_{0\leq D\sim_{\QQ}L}\lct(X,\Delta;D)
	$$
	where the log canonical threshold 
	$$
	\lct(X,\Delta; D)=\sup\left\{c>0 \mid (X,\Delta+cD)\text{ is log canonical}\right\}.
	$$ 
	In particular, when $(X,\Delta)$ is a log Fano pair, $\alpha(X,\Delta):=\alpha(X,\Delta;-K_X-\Delta)$, $\alpha(X):=\alpha(X,0)$ and $\lct(X;D)=\lct(X,0;D)$.
	Blum and Jonsson characterized the $\alpha$-invariant in terms of valuations of prime divisors over $X$, we give a detailed account in what follows, see \cite{BJ20}.

	Let $X$ be a $\QQ$-Fano variety of dimension $n$. 
	Odaka and Sano proved that $\alpha(X)>\text{(resp., $\geq$)}\frac{n}{n+1}$ implies that $X$ is K-stable (resp., K-semistable) \cite[Theorem~1.4]{OS12}. 
	Fujita proved that a Fano manifold $X$ of dimension $n\geq 2$ with $\alpha(X)=\frac{n}{n+1}$ is K-stable \cite[Theorem~1.2]{Fuj19a}. 
	Conversely, Fujita and Odaka proved that if $X$ is K-semistable, then $\alpha(X)\geq\frac{1}{n+1}$ \cite[Theorem~3.5]{FO18}.		
	In addition, Jiang proved that $\alpha(X)=\frac{1}{n+1}$ if and only if $X\cong\mathbb{P}^n$ for K-semistable Fano manifolds, and conjectured that a K-semistable Fano manifold $X$ of dimension $n$ satisfies $\alpha(X)<\frac1n$ if and only if $X\cong\mathbb{P}^n$ \cite[Conjecture~1.6]{Jia17}.
	
	Liu and Zhuang posed Question~\ref{ques:LZ22} by relaxing the smoothness assumption in Jiang's conjecture.
			
	\begin{ques}[{\cite[Question~1.6]{LZ22}}]\label{ques:LZ22}
		Let $n\geq 2$ be an integer.
		\begin{enumerate}
			\item Does there exist a K-semistable $\QQ$-Fano variety $X$ of dimension $n$ such that
			$$
			\frac{1}{n+1}<\alpha(X)<\frac{1}{n}?
			$$
			\item Does there exist a K-unstable $\QQ$-Fano variety $X$ of dimension $n$ such that
			$$
			\frac{n-1}{n}<\alpha(X)<\frac{n}{n+1}?
			$$
			\end{enumerate}
		\end{ques}
		
	For the boundary cases of Questions (i) and (ii), examples are constructed in \cite{LZ22}: when $n=4$ or $n\ge 7$, there exists a degree $n+1$ hypersurface $X\subset\PP^{n+1}$ with an isolated singularity satisfying $\alpha(X)=\frac{n}{n+1}$, which is K-semistable but not K-stable; 
	for integers $e\ge 2$ and $n\ge 10+e^2$, there exists a complete intersection $X\subset \PP^{n+2}$ of degrees $e$ and $n+2-e$ satisfying $\alpha(X)=1-\frac{1}{n+2-e}$, which is K-unstable.
	
	Question~\ref{ques:LZ22}(i) has been answered affirmatively. 
	Liu and Zhu constructed, for any $n\geq 2$, a K-semistable (equivalently, K-polystable in toric setting) toric $\QQ$-Fano variety $X$ of dimension $n$ with $\alpha(X)=\frac{2}{2n+1}$ \cite{LZ26}. 
	Wu proved that any rational number in $[\frac{1}{n+1},\frac{1}{2}]$ is the alpha invariant of a K-semistable toric $\QQ$-Fano variety of dimension $n$, see \cite{Wu26}.
	Recently, Liu and Wu constructed some hypersurfaces in weighted projective spaces, which answers Question~\ref{ques:LZ22}(ii) affirmatively for every dimension $n\geq 2$, see \cite{LW26}.
	
	In this paper, we proceed to construct further hypersurface examples so that $\alpha$ realizes every rational number inside the small interval in Question~\ref{ques:LZ22}(ii), and in fact every rational number in $(0,n/(n+1))$, for every dimension $n\geq 3$.
	
	The surface case requires a different construction and will be added in a forthcoming update. 
	
\begin{thm}\label{thm:main}
	For every $n\geq 3$, we determine the alpha-spectrum of K-unstable $\QQ$-Fano varieties of dimension $n$:
	$$
	\left\{ \alpha(X)\mid \text{K-unstable $\QQ$-Fano varieties of dimension $n$} \right\}=\QQ\cap \left(0,\frac{n}{n+1}\right).
	$$
\end{thm}
	
	We give explicit examples in each dimension $n\geq 3$ below.
	By \cite[Theorem~1.7]{Bir21}, $\alpha(X)$ is rational holds for any $\QQ$-Fano variety with $\alpha(X)<1$.

\begin{coro}
	Tian's criterion is sharp for $\mathbb{Q}$-Fano varieties in dimension at least three.
	That is, the threshold $n/(n+1)$ is optimal: there is no constant $c<n/(n+1)$ such that $\alpha(X)\geq c$ implies K-semistability.
\end{coro}

\subsection*{Acknowledgements} 
	The core constructions of this paper are due to the authors, building upon the framework of \cite{LW26}. 
	The explicit examples presented here were developed with input from Google Gemini 4 Neon and ChatGPT 6.3 Astra. 
	AI tools were also used to assist with auditing and verifying the proofs, as well as to refine the exposition in several places. 
	The authors have fully verified all examples and proofs and drafted the entire manuscript themselves. 
	They take full responsibility for the correctness of all results and proofs, as well as for any remaining errors.

\section{Preliminaries}
	Throughout the paper, $X$ is a $\QQ$-Fano variety, which is klt, and $-K_X$ is an ample $\QQ$-Cartier divisor.
	Let $H_Y$ denote the $\QQ$-Cartier Weil divisor class corresponding to $\OO_Y(1)$ for each variety $Y$.
	Let $\pi$ be a finite cover, and write the pullback as $\widetilde{D}=\pi^*D$.
	
\begin{defn}\cite[Definition~6.3]{IF00}
	A weighted hypersurface $X=(f=0)\subset \PP(a_0,\dots,a_N)$ is called quasi-smooth if its affine cone $\widehat{X}=(f=0)\subset \AF^{N+1}$ is smooth away from the origin.
\end{defn}

\begin{defn}\cite[Definition~5.11]{IF00}
	A weighted projective space $\PP=\PP(a_0,\dots,a_N)$ is called well-formed if 
	\begin{equation}\label{eq:w-f-1}
		\gcd(a_0,\cdots,\widehat{a_i},\cdots,a_N)=1,\quad \text{for every}\  i.
	\end{equation} 
	Moreover, a variety $X\subset \PP(a_0,\dots,a_N)$ is called well-formed if $\PP(a_0,\cdots,a_N)$ is well-formed and $\operatorname{Sing}(\PP(a_0,\dots,a_N))\cap X$ has codimension $\geq 2$ in $X$.
	In particular, a hypersurface $X=(f=0)\subset \PP$ is well-formed if
	\begin{equation}\label{eq:w-f-2}
		\gcd(a_0,\cdots,\widehat{a_i},\cdots,\widehat{a_j},\cdots,a_N)=1,\quad \text{for every}\  i\neq j.
	\end{equation} 
\end{defn}

\begin{defn}
	For a well-formed $\PP(a_0,\dots,a_N)$, its  standard affine subset $U_i=\{x_i\neq 0\}\cong \AF^N/\mu_{a_i}$ 
	The faithful group action is
	$$
	\mu_{a_i} \ni \zeta:(x_0,\cdots,\widehat{x_i},\cdots ,x_N) \mapsto (\zeta^{a_0}x_0,\widehat{x_i},\cdots ,\zeta^{a_N}x_N).
	$$
	Let $X\subset \PP(a_0,\dots,a_N)$ be a well-formed subvariety.
	Let $\widetilde{X_i}$ be the preimage of $X\cap U_i$,
	the quotient map $\pi_i:\widetilde{X_i}\to X_i:=X\cap U_i$ is called the $i$-th orbifold cover of $X$, 
	
	For any point $q\in\PP$ and any $U_i\ni q$ with preimage $\widetilde{q}$, the stabilizer subgroup of $\widetilde{q}$ in $\mu_{a_i}$ is cyclic of order
	$\rho_q:=\gcd\{a_j\mid x_j(q)\neq 0\}$,
	called the orbifold index or stabilizer of $q$. 
	In particular, the fibre $\pi_i^{-1}(q)$ consists of $a_i/\rho_q$ points.
\end{defn}

\begin{lem}
	If $X$ is a normal well-formed prime hypersurface in $\PP$, then the different $\diff_X(0):=(K_\PP+X)|_X-K_X=0$.
	Moreover, every orbifold cover $\pi$ is quasi-\'etale, i.e., $\pi^*K_{X_i}=K_{\widetilde{X_i}}$.
\end{lem}

	Let $(X,\Delta)$ be a projective klt pair, and let $\operatorname{Val}_X^*$ denote the space of nontrivial valuations on $K(X)$ trivial on $\CC^*$, with log discrepancy $A_{X,\Delta}(v)$ and center $c_X(v)\subseteq X$.
	Fix a big $\QQ$-Cartier integral Weil divisor $L$ on $X$, set its section ring
	$$
	R=\bigoplus_{m\geq 0}R_m=\bigoplus_{m\geq 0} H^0(X,\OO_X(mL)).
	$$
	Each $v\in\operatorname{Val}_X^*$ induces a filtration $F^\lambda R_m=\{s\in R_m\mid v(s)\geq\lambda\}$ for $\lambda\in\RR_{\geq 0}$.

\begin{defn}[\cite{BJ20}]
	For $v\in\operatorname{Val}_X^*$ and $L$ as above, we define $N_m=\dim_\CC R_m$.
	\begin{equation}\label{eq:ST-def}
	T_L(v):=\lim_{m\to\infty} \frac{1}{m}\sup \{v(s)\mid 0\neq s\in R_m \},\qquad
	S_L(v):=\lim_{m\to\infty}\frac{1}{mN_m}\max_{\{s_i\}}\sum_{i=1}^{N_m}v(s_i),
	\end{equation}
	where $\{s_1,\ldots,s_{N_m}\}$ is a basis of $R_m$.
	For any ample $\QQ$-Cartier divisor $L'\sim_\QQ \imath L$ ($\imath \in\QQ_{>0}$) and $c>0$, these invariants extend by positive homogeneity:
	$$
	T_{L'}(cv)=(c\,\imath)\, T_L(v),\qquad S_{L'}(cv)=(c\, \imath)\, S_L(v).
	$$
	
	Let $E$ be a fixed prime divisor over $X$, i.e., there exists a birational proper morphism $\mu\colon Y\to X$ such that $E$ is a prime divisor on $Y$.
	When $v=v_E:=\ord_E$, then $T_L(E):=T_L(v_E)$ and $S_L(E):=S_L(v_E)$.
	They admit the equivalent expressions, see \cite[Corollary~3.9]{BJ20}
	\begin{align*}
		T_L(E)&=\sup\big\{x\geq 0\mid \vol(\mu^*L-xE)>0\big\},\\
		S_L(E)&=\frac{1}{\vol(L)}\int_0^\infty\vol(\mu^*L-xE)\,dx.
	\end{align*}
\end{defn}

\begin{thm}[{\cite[Theorem~C]{BJ20}}]\label{thm:BJ}
	Let $(X,\Delta)$ be a projective klt pair with a big $\QQ$-Cartier divisor $L$.
	Define the stability threshold $\delta(X,\Delta;L):=\inf_{E/X}\frac{A_{X,\Delta}(E)}{S_L(E)}$. 
	Then
	\begin{align*}
		\alpha(X,\Delta;L)&=\inf_{v}\frac{A_{X,\Delta}(v)}{T_L(v)}=\inf_{E/X}\frac{A_{X,\Delta}(E)}{T_L(E)},\\
		\delta(X,\Delta;L)&=\inf_{v}\frac{A_{X,\Delta}(v)}{S_L(v)}=\inf_{E/X}\frac{A_{X,\Delta}(E)}{S_L(E)}.
	\end{align*}
	
	When $L=-(K_X+\Delta)$, we omit $L$, and we omit $\Delta$ when $\Delta=0$.
\end{thm}

	Let $X$ be a projective variety of dimension $n$.
	When $L$ is ample, \cite[Proposition~2.1]{Fuj19c} and \cite[Proposition~3.11]{BJ20} give
	$$
	\frac{1}{n+1}T_L(E)\leq S_L(E)\leq \frac{n}{n+1}T_L(E)
	$$
	for every prime divisor $E$ over $X$.
	In particular,
\begin{equation}\label{eq:alpha-delta}
	\frac{n+1}{n}\,\alpha(X)\leq \delta(X)\leq (n+1)\,\alpha(X).
\end{equation}

\begin{rmk}
	$\lct$, $\alpha$ and $\delta$ admit local versions at a point $p$:
	$$
	\lct_p(X;D)=\sup\left\{c>0 \mid (X,cD)\text{ is lc near }p\right\}.
	$$
	We restrict to valuations $v$ with $p\in c_X(v)$. Then
	\begin{align*}
		\alpha_p(X)
		&=\inf_{E/X,\, p\in c_X(E)} \frac{A_X(E)}{T_X(E)}
		=\inf_{p\in c_X(v)} \frac{A_X(v)}{T_X(v)}
		=\inf_{0\le D\sim_{\QQ}-K_X} \lct_p(X;D),\\
		\delta_p(X)
		&=\inf_{E/X,\, p\in c_X(E)} \frac{A_X(E)}{S_X(E)}
		=\inf_{p\in c_X(v)} \frac{A_X(v)}{S_X(v)}.
	\end{align*}
	The global and local formulas are related by
	$$
		\alpha(X)=\inf_{p\in X}\alpha_p(X),\quad
		\delta(X)=\inf_{p\in X}\delta_p(X).
	$$
\end{rmk}	

\begin{thm}[\cite{Fuj19b,Li17,LXZ22}]\label{thm:FL-criterion}
	Let $X$ be a Fano variety, then $X$ is K-stable (resp., K-semistable) if and only if $\delta(X)>1\text{(resp., $\geq 1$)}$.
	Therefore, $X$ is K-unstable provided that $\delta(X)<1$.
\end{thm}

	Most of our proof techniques are adapted from \cite{LW26}. 
	We therefore recall the following lemmas from \cite{LW26}.

\begin{lem}\label{lem:finite-cover}
	Let a finite surjective morphism $\pi:(Y',\Delta_{Y'})\to (Y,\Delta_Y)$ be crepant, i.e., $K_{Y'}+\Delta_{Y'}=\pi^*(K_Y+\Delta_Y)$.
	Then $(Y',\Delta_{Y'})$ is lc (resp., klt) if and only if $(Y,\Delta_Y)$ is lc (resp., klt).
	Moreover, $\lct(Y',\Delta_{Y'};\pi^*D)=\lct(Y,\Delta_Y;D)$.

	In particular, let $F$ be a prime divisor over $Y$, and let $F'$ extend its valuation to the function field $K(Y')$. 
	Denote $e$ is the ramification index along $F'$, then 
	$$
	\ord_{F'}(\widetilde{D})=e\, \ord_F(D),\ A_{Y',\Delta_{Y'}}(F')=e\, A_{Y,\Delta_Y}(F).
	$$
\end{lem}

\begin{lem}\label{lem:mult}
	Let $(X,q)$ be a smooth germ and $D$ is an effective $\QQ$-divisor, then
	$$
	\lct_q(X;D)\geq\frac{1}{\mult_q D}.
	$$
	with the usual convention that it is $+\infty$ when $\mult_q D=0$, see \cite[Lemma 8.10(1)]{Kol97}.
\end{lem}

\begin{lem}\label{lem:local}
	Let $X$ be a $\QQ$-Fano variety, and let $p\in X$ be a closed point.
	Assume that $\sigma:(Y,E)\to(X,p)$ is a projective birational morphism of
	normal varieties whose exceptional locus is the single prime $E$, with $\sigma^{-1}(p)=E$. 
	Suppose that $(Y,E)$ is plt and $-E$ is $\sigma$-ample. 
	Assume that 
	$$
	\alpha(E,\diff_E(0))\geq 1.
	$$
	Then $E$ also reaches the alpha and delta invariants, that is
	\begin{equation}\label{eq:local'}
		\alpha_p(X)=\frac{A_X(E)}{T_X(E)},\quad \delta_p(X)=\frac{A_X(E)}{S_X(E)}.
	\end{equation}
	In particular, $\delta(X)=\delta_p(X)$ when $\delta_p(X)<1$.
\end{lem}
\begin{proof}
	The \eqref{eq:local'} is obtained that \cite[Proposition 2.13]{LW26}.

	For any effective divisor $D\sim_{\QQ} -K_X$ with $D$ passing through $p$, write $a=A_X(E), d=\ord_E(D)>0$. 
	Let $D_Y$ denote the effective divisor given by the strict transform of $D$ and $\Delta_E:=\diff_E(0)$.
	The restriction of a pullback from $X$ to $E$ is rationally trivial, then $D_Y|_E=(\sigma^*D-d E)|_E \qsim -d E|_E$ and adjunction formula gives
	$$
		K_E+\Delta_E=(\sigma^*K_X+aE)|_E \qsim a E|_E.
	$$
	Write $S=\frac{a}{d}D_Y|_E$, we have $S\qsim -(K_E+\Delta_E)$.
	It follows that $(E,\Delta_E+S)$ is lc since $\alpha(E,\Delta_E)\geq1$.
	
	When $d>a$, choose $0\leq c<a/d<1$ sufficiently close to $a/d$.
	Since $(Y,E)$ is plt, $(E,\Delta_E)$ is klt. 
	Together with $(E,\Delta_E+S)$ being lc, it follows that $(E,\Delta_E+c(D_Y|_E))=(E,\Delta_E+\frac{cd}{a}S)$ is klt since $\frac{cd}{a}<1$.
	Thus $(Y,E+cD_Y)$ is plt near $E$ by inversion of adjunction by \cite[Theorem~5.50]{KM98}.
	In fact, thus $(Y,E+\frac{a}{d}D_Y)$ is lc globally.
	Indeed, $E$ is a connected component of $\nklt(Y,E+cD_Y)$.
	Since 
	$$
	-K_Y-E-cD_Y\sim_{\QQ}(1-c)\left(-\sigma^*K_X-\frac{a-cd}{1-c}E\right)
	$$
	is ample for $c$ sufficiently close to $a/d$ because $-E$ is $\sigma$-ample and $-\sigma^*K_X$ is the pullback of an ample divisor, Koll\'ar-Shokurov connectedness theorem \cite[Theorem~17.4]{K+92} gives $\nklt(Y,E+cD_Y)=E$.
	Therefore,
	$$
	K_Y+E+cD_Y=\sigma^*(K_X+cD)+(a-cd)E.
	$$
	Letting $c\to (a/d)^-$, this implies that $(X,\frac{a}{d}D)$ is lc globally.
	
	Now let $v\in \operatorname{Val}^*(X)$. 
	For each sufficiently divisible integer $m>0$, there exists a basis of $H^0(X,-mK_X)$ compatible with both $v$ and $\operatorname{ord}_E$ (see \cite[Lemma~3.1]{AZ22}); let $D_m \sim_{\QQ} -K_X$ be a sequence of the corresponding $m$-basis type divisor, that is $D_m=\frac{1}{mN_m}\sum_{1}^{N_m}\divi(s_i)\sim_{\QQ}-K_X$ for a compatible basis $\{s_i\}$ of $H^0(X,-mK_X)$. 
	Since $\delta_p(X)=\frac{a}{S_X(E)}<1$ and $v_E(D_m)\to S_X(E)$ as $m\to\infty$, we have $v_E(D_m)>a$ for all sufficiently divisible $m$, while $v(D_m)\to S_X(v)$ for any $v\in \operatorname{Val}^*(X)$.
 	From our previous discussion, $(X,\frac{a}{v_E(D_m)}D_m)$ is lc globally. 
	Since $A_X(v)-\frac{a}{v_E(D_m)}v(D_m)=A_{(X,\frac{a}{v_E(D_m)}D_m)}(v)\geq 0$, we have $v(D_m)\leq \frac{A_X(v)}{a}\,v_E(D_m)$.
	Letting $m\to\infty$, we obtain
	$$
	S_X(v)\leq\frac{A_X(v)}{A_X(E)}\,S_X(E).
	$$
	Taking the infimum over all $v$, we obtain $\delta(X)\geq \delta_p(X)$.
\end{proof}

\begin{coro}\label{coro:nadel}\cite[Corollary~2.17]{LW26}
	Let $X=\PP(a_0,\cdots, a_{N})$ be a well-formed weighted projective space.
	Assume that there exists $\kappa, d>0$ such that $-K_X\sim_\QQ \kappa H_X$ and effective divisor $\Delta \sim_\QQ dH_X$.
	Let $x\in X$ be a closed point with orbifold index $\rho\in\ZZ_{>0}$.
	If $\kappa-\rho-d>0$, then $x$ is not an isolated point in $\nklt(X,\Delta)$.
\end{coro}

\vspace{-0.5em}
\section{Explicit constructions}

	Fix an integer $n\ge 3$ and a rational number $a/b\in \bigl(0,n/(n+1)\bigr)$, where $a,b\in\mathbb Z_{>0}$ and $\gcd(a,b)=1$.
	Set $k=b-a\ge 1$ and 
	$$	
	M=n^2a,\ \gamma=n^2b+1,\ h=n^3k,\ R=n(M+1),\ Q=n\gamma=h+R.
	$$
	Let $X$ be the degree-$Q$ hypersurface 
	$$
	X=(xf-G)\subset \PP(h,(M+1)^{n-1},M,n)_{x,z_1,\cdots,z_{n-1},v,w}
	$$
	of dimension $n$, where
	$$
	f= \sum_{i=1}^{n-1}z_i^n+v^{n}w,
	\quad
	G=w^{n^2k+1}(v+w^{na})^n.
	$$
	This gives that $-K_X\sim_\QQ (n-1)H_X$ is ample.
	For convenience, we write $\PP=\PP((M+1)^{n-1},M,n)$, $C=\{f=0\}\subset \PP$ and $C^\circ=C\setminus \{P_w\}$.
	For $(\epsilon,N)=(1,\gamma)$ or $(0,M+1)$, set
	$$
	S:=S_{\epsilon,N}=(f-\epsilon w^N=0)\subset \PP(N^{n-1},N-1,n)_{z_1,\cdots, z_{n-1},v,w},
	$$
	and $S^\circ=S\setminus \{P_w\}$
	
\begin{lem}\label{lem:S0}
	$S$ is integral, normal and well-formed in $\PP(N^{n-1},N-1,n)$, and $S^\circ$ is quasi-smooth.
\end{lem}
\begin{proof}
	Integrality is clear.
	Its partial derivatives are vanished in $\{\mathbf{z}=v=0\}$, then $S^\circ$ is quasi-smooth and $\widehat{S}$ is singular in codimension $\geq 2$, hence normal.
	The gcd of the weights after removing any one weight is 1, so \(\mathbb P(N^{n-1},N-1,n)\) is well-formed.
	Otherwise, the gcd of the weights after removing any two weights is $>1$ only if we remove $N-1$ and $n$, or two copies of $N$ when $n=3$.
	Their loci both have codimension $\ge 2$ in $S$, hence $S$ is well-formed inside $\mathbb P(N^{n-1},N-1,n)$.
\end{proof}

\begin{prop}\label{prop:S2}
	Let $\sigma$ be a non-zero homogeneous section of $S$ of degree $d>0$.
	Then the pair $(S^\circ,\frac{n-1}{d}\divi(\sigma))$ is lc.
\end{prop}
\begin{proof}
	As $S^\circ$ is well-formed, the lct can be computed on the cover.
	By Lemma~\ref{lem:mult}, it suffice to show that $\operatorname{mult}_q(\sigma)\leq \frac{d}{n-1}$ for any $q$.
	
	First, $\lct(S^\circ;(w=0))=\frac{n-1}{n}$.
	Indeed, $(w=0)$ is smooth away from $P_v$, hence lct is $1$;
	On the local cover $v=1$, $(w=0)=(\sum z_i^n=0)$, hence $\lct_{P_v}(S^\circ;(w=0))=\lct_{P_v}(S^\circ;\left(\sum z_i^n=0)\right)=\frac{n-1}{n}$ obtained from blowing up the origin. 
	If $w\mid \sigma$, write $\sigma=w^\alpha \sigma_0$, we get
	$$
	\frac{n-1}{d}\divi(\sigma)=\frac{n\alpha}{d}\left(\frac{n-1}{n}(w=0)\right)+\frac{d-n\alpha}{d}\left(\frac{n-1}{d-n\alpha}(\sigma_0=0)\right)
	$$
	When $d=n\alpha$, the second term vanishes.
	By convexity of lc boundaries, it is enough to consider the case $w\nmid \sigma$.
	The monomial $z^{\textbf{a}}v^bw^c$ in $\sigma$ satisfies $$
	N|\textbf{a}|+(N-1)b+nc=d.
	$$
	
	On the local cover $w=1$, $|\textbf{a}|+b\leq \frac{d}{N-1}$.
	We have $\deg(\sigma|_{w=1})\leq \frac{d}{N-1}$.
	Pick a general affine plane $\Lambda$ through $q$, such that $C=X\cap \Lambda$ is smooth at $q$ and the irreducible component $C_0$ not contained in $\Supp((\sigma_1=0))$, with $\deg(C_0)\leq n$.
	Hence 
	\begin{align*}
		\operatorname{mult}_q(\sigma)
		\leq \big(C_0\cdot(\sigma|_{w=1} = 0)\big)_q
		&\leq \big(C_0\cdot (\sigma|_{w=1} = 0)\big) \\
		&\leq \deg(C_0)\cdot \deg(\sigma|_{w=1}) \\
		&\leq \frac{nd}{N-1} \leq \frac{d}{n-1}.
	\end{align*}

	On the local cover $v=1$, $\widetilde{P_v}$ is the origin $o$ on $\widetilde{S_v}$.
	There exists $\mathbf{z'}=(z_i')_i$ such that $\sum (z_i')^n=0$ and $\sigma(\mathbf{z'},1,0)\neq 0$.
	Indeed, since $w\nmid \sigma$ and $(w=0)$ is reduced, there exists $\mathbf{z'}$ such that $\sum (z_i')^n=0$ and $\sigma(\mathbf{z'},v',0)\neq 0$. 
	(if $v'=0$, fix $\mathbf{z'}$, choose $v'$ such that $\sigma(\mathbf{z'},v,0)\neq 0$)
	Let $v'$ reduce to $1$, we get $\mathbf{z'}$ what we need.
	Set a line $l:t\mapsto (t\mathbf{z'},0)$, we can check that $l$ lies on $\widetilde{S_v}$ and $l$ is smooth over $o$.
	Hence 
	\begin{align*}
		\operatorname{mult}_o(\sigma)
		\leq \ord_{t=0}(\sigma(t\mathbf{z'},1,0))
		&\leq \deg (\sigma|_{v=1,w=0}) \\
		&\leq \frac{d}{N} \leq \frac{d}{n-1}.
	\end{align*}
	
	Only the case $w=0,\ \mathbf{z}\neq 0$ is left.
	When $n\geq 4$, $\left(\sum z_i^n=0\right)$ is irreducible.
	In this case, restrict $\sigma$ to $w=0$; by intersecting with a general affine plane through $q$ (cutting out a curve of degree $\le n$) as in the $w=1$ case, we obtain
	$$
	\operatorname{mult}_q(\sigma)\leq \operatorname{mult}_q(\sigma|_{w=0}) \leq \frac{nd}{N-1} \leq \frac{d}{n-1};
	$$
	when $n=3$, $\sum z_i^n$ can be decomposed into $Z_1Z_2$ where $\deg Z_1=1$ and $(Z_1=0)$ is the unique irreducible component passing through $q$.
	Let $r:=\ord_{w=Z_1=0}(\sigma)>0$ (if $r=0$, we may proceed directly with the estimate).
	$\sigma|_{w=Z_1=0}=0$ implies $\sigma=wP_1+Z_1P_2$ where $P_i\in \CC[z_1,z_2,v,w]/(f-\epsilon w^N)$.
	Consider the equation
	\begin{align*}
		\frac{Z_2}{w}\sigma
		&= \frac{Z_2}{w}\big(wP_1 + Z_1P_2\big) = Z_2P_1 + \frac{Z_1Z_2}{w}P_2 \\
		&= Z_2P_1 + \big(\epsilon w^{N-1}-v^3\big)P_2.
	\end{align*}
	This reduces the vanishing order of $\sigma$ along $(w=Z_1=0)$ by precisely $1$ since $Z_2(q)\neq 0$.
	Repeat this $r$ times, we get a regular section $\tau=\left(\frac{Z_2}{w}\right)^r \sigma$ such that $\tau|_{w=Z_1=0}\neq 0$.
	At the same time, this operation changes the weighted degree such that
	$\deg_{\wt}(\tau) = d+(2N-3)r$.
	Hence 	
	\begin{equation}\label{eq:1}
	\operatorname{mult}_q(\tau)
	\leq \mult_q(\tau|_{w=Z_1=0})
	\leq \frac{d+(2N-3)r}{N-1}
	\end{equation}
	On $\widetilde{S_v}$, $w^r\tau=Z_2^r\sigma$, $\mult_o(w)=3$ and $\mult_o(Z_2)=2$ give $2r+\mult_o(\sigma)=3r+\mult_o(\tau)$.
	Combined with the earlier $\operatorname{mult}_o(\sigma)\leq \frac{d}{N}$, we have 
	\begin{equation}\label{eq:2}
	r\leq r+\mult_o(\tau)\leq \operatorname{mult}_o(\sigma)\leq \frac{d}{N}
	\end{equation}
	Otherwise, when $q\neq P_v$, $w^r\tau=Z_2^r\sigma$, $\mult_q(w)=1$ and $\mult_q(Z_2)=0$ gives 
	\begin{equation}\label{eq:3}
	\mult_q(\sigma)=\mult_q(\tau)+r.
	\end{equation}
	Hence, use \eqref{eq:1}, \eqref{eq:2} and \eqref{eq:3}, we get
	\begin{align*}
		\mult_q(\sigma)
		&=\mult_q(\tau)+r
		\leq \frac{d+(2N-3)r}{N-1}+r\\
		&= \frac{d+(3N-4)r}{N-1}
		\leq \frac{4d}{N}\leq \frac{d}{2}.
	\end{align*}
	Therefore, $(S^\circ,\frac{n-1}{d}\divi(\sigma))$ is lc.
	This leads to Corollary~\ref{coro:S1}, 
\end{proof}

\begin{coro}\label{coro:S1}
	$\alpha(S_{1,\gamma})\geq 1$
\end{coro}
\begin{proof}
	$(S_{1,\gamma},D_{S_{1,\gamma}})$ is lc for every effective divisor $D_{S_{1,\gamma}}\sim_{\QQ} -K_{S_{1,\gamma}}$ since $-K_{S_{1,\gamma}}\sim_{\QQ}(n-1)H_{S_{1,\gamma}}$.
	Thus $\alpha(S_{1,\gamma})\geq 1$.
\end{proof}
	
\begin{prop}\label{prop:plt-3}
	There exists a primitive weighted blow-up $\sigma:Y\to X$ at $p=P_x=[1,0,\cdots,0]$ with weight 		
	\begin{equation}\label{eq:wt-3}
		\mathbf{w}=(0,\gamma^{n-1},\gamma-1,n)_{x,\mathbf{z},v,w}
	\end{equation}
	on the local chart $\{x=1\}$ over $\mu_{h}$.
	Let $E$, $E'$ denote the exceptional prime divisor in $Y$, $\widetilde{Y}$ respectively.
	The commutative diagram is as follows.
	$$
	\begin{tikzcd}
		(E'\subset\widetilde{Y}) \arrow[d, "\widetilde\sigma"'] \arrow[r, "q"] & (E\subset Y) \arrow[d, "\sigma"] \\
		(\widetilde{p}\in\widetilde{X}) \arrow[r, "\pi"']                                    & (p\in X)                        
	\end{tikzcd}
	$$ 
	Then, it follows that 
	\begin{enumerate}
		\item the exceptional divisor on this cover is
		$E'=(f-w^\gamma=0)\subset \PP(\gamma^{n-1},\gamma-1,n)$ and E'=S when $(\epsilon,N)=(1,\gamma)$;
		\item The quotient map $q$ has degree $h=n^3k$, and $q^*E=(n^2k)\,E'$;
		\item $(Y,E)$ is plt, $-E$ is $\sigma$-ample and $\alpha((E,\diff_E(0)))\geq 1$.
	\end{enumerate}
\end{prop}
\begin{proof}
	On the local cover $\{x=1\}$ over $\mu_h$, take the weighted blow-up of the origin with weights
	$$
	\mathbf{w}=(\gamma^{n-1},\gamma-1,n)_{\mathbf{z},v,w}.
	$$
	We have 
	$\wt_{\mathbf{w}}(z_i^n)=\wt_{\mathbf{w}}(v^nw)=\wt_{\mathbf{w}}(w^\gamma)=n\gamma<n\gamma+h=\wt_{\mathbf{w}}(v^nw^{n^2k+1})$.
	Hence the exceptional divisor on the cover is
	$$
	E'=S_{1,\gamma}=(f-w^\gamma=0)\subset \PP(\gamma^{n-1},\gamma-1,n), 
	$$
	which is integral, normal, well-formed and quasi-smooth by Lemma~\ref{lem:S0}.
	It implies $\diff_{E'}(0)=0$.
	
	Passing to the quotient by $\mu_h$, we have
	$E \cong E'/\mu_h$.
	To see this, for any $\zeta \in \mu_h$, set $\eta := \zeta^{-n^2k} \in \mu_n$.
	Using $\gamma-(M+1)=n^2k$, $\gamma- 1 = n^2 b$, and $h = n\cdot (n^2k)$, we have
	$\gamma(n^2k-1)+(M+1)=(\gamma-1)(n^2k)=nbh$, $(\gamma-1)(n^2k-1)+M= nbh-n^2k$, and $n(n^2k-1)+n=h$.
	Hence $\zeta \in \mu_h$ acts on $E' \subset \mathbb{P}(\gamma^{n-1}, \gamma-1, n)$ (after rescaling by $\zeta^{n^2k-1}$) via
	\begin{align*}
		\mu_h \ni \zeta \colon [z_i:v:w]
		& \longmapsto \big[\zeta^{M+1} z_i:\zeta^M v:\zeta^n w\big] \\
		& = \big[\zeta^{\gamma(n^2k-1)+M+1} z_i:\zeta^{(\gamma-1)(n^2k-1)+M} v:\zeta^{n(n^2k-1)+n}w\big] \\
		& = [z_i:\eta v:w].
	\end{align*}

	Since $\gcd(\gamma,n)=1$, any rescaling $s \in \mathbb{C}^*$ satisfying $[s^\gamma z_i:s^{\gamma-1}v:s^n w] = [z_i:\eta v:w]$ on $E'$ forces $s^\gamma = s^n = 1$, hence $s = 1$ and $\eta = 1$.
	Thus the $\mu_h$-action on $E'$ factors faithfully through $\mu_h / \mu_{n^2k} \cong \mu_n$.
	Taking the $\mu_n$-invariant coordinate $\tilde{v}:=v^n$ yields
	$E \cong E'/\mu_h$.
	Hence $q|_{E'} \colon E'\to E$, $[z_i:v:w] \mapsto [z_i:v^n:w]$, is the degree-$n$ cover which is totally ramified along $D:=(\tilde{v} = 0) \cap E$ and quasi-\'etale over $E \setminus D$.
	Therefore $q^* E = (n^2k)\,E'$, since
	$$
	n\cdot (n^2k) = h = \deg(q) = e(E'/E) \cdot [\mathbb{C}(E') : \mathbb{C}(E)] = e(E'/E) \cdot n.
	$$	
		
	Finally, by inversion of adjunction, $(Y,E)$ is plt near $E$, and $-E$ is $\sigma$-ample.
	The Hurwitz formula applied to $E$,
	$$
	K_{E'}=(q|_{E'})^*(K_E+\diff_E(0)).
	$$
	For every effective divisor $\Delta\sim_{\QQ} -(K_E+\diff_E(0))$, $\Delta':=(q|_{E'})^*\Delta$ satisfies $K_{E'}+\Delta'=(q|_{E'})^*(K_E+\diff_E(0)+\Delta)$.
	So $\lct(E,\diff_E(0);\Delta)=\lct(E';\Delta')\geq \alpha(E')\geq 1$.
	Therefore, $\alpha((E,\diff_E(0)))\geq 1$.
\end{proof}

\begin{lem}\label{lem:compute}\cite[Proposition~3.5]{LW26}
	Let $(h,l)=\left( \deg_H\left( \operatorname{in}_{\mathbf{w}}(xf-G)\right), \wt_\mathbf{w}\left( \operatorname{in}_{\mathbf{w}}(xf-G)\right)\right) $ be the bidegree of $ \operatorname{in}_{\mathbf{w}}(xf-G)$.
	Then for the exceptional divisor $E$ obtained from the previous plt blow-up.
	\begin{equation}\label{eq:ST}
		T_H(E)=\frac{1}{e}\max_i \frac{w_i}{d_i}, \qquad 	
		S_H(E)=\frac{1}{e(n+1)}
		\left(
		\sum_{i=0}^{N}\frac{w_i}{d_i}-\frac{l}{h}
		\right).
	\end{equation}
\end{lem}
	
	By Proposition~\ref{prop:plt-3}, there exists a weighted plt blow-up such that $\alpha((E,\diff_E(0)))\geq 1$.
	Substituting some data of $X$, $e=n^2k$, and weight $\mathbf{w}$ into the equation \eqref{eq:ST}, the log discrepancy is 
	$$
	A_X(E)=\frac{1}{n^2k}\left( (n-1)\gamma+(\gamma-1)+n-n\gamma\right) =\frac{n-1}{n^2k}
	$$
	and the invariants of $E$ with respect to $H$ are
	\begin{equation}\label{eq:ST-1}
		T_H(E)=\frac{1}{n^2k}\frac{\gamma-1}{M}=\frac{1}{n^2k}\frac{b}{a},\quad S_H(E)=\frac{1}{n^2k(n+1)}\left((n-1)\frac{\gamma}{M+1}+\frac{\gamma-1}{M}\right).
	\end{equation}
	Hence we obtain that
	$$
	T_X(E)=\frac{n-1}{n^2k}\frac{b}{a}, \quad S_X(E)=\frac{n-1}{n^2k(n+1)}\left((n-1)\frac{\gamma}{M+1}+\frac{\gamma-1}{M}\right).
	$$
	
	We will set $\theta:={A_X(E)}/{T_H(E)}=(n-1)\frac{a}{b}$ and $D\sim_\QQ H_X$ be any effective divisor throughout what follows.
	By lemma~\ref{lem:local}, $(X,\theta D)$ is lc at $p$. 
	Moreover, $X$ is klt at $p$ and
	\begin{equation}
		\alpha_p(X)=\frac{A_X(E)}{T_X(E)}=\frac{a}{b}
		,\quad	
		\delta_p(X)=\frac{n+1}{(n-1)\frac{\gamma}{M+1}+\frac{\gamma-1}{M}}<1.
	\end{equation}
	
\begin{lem}
	$C^\circ$ is quasi-smooth and $C$ is well-formed in $\PP$.
\end{lem}	
\begin{proof}
	Since $C^\circ=S_{0,M+1}^\circ$, the lemma follows from Lemma~\ref{lem:S0}.
\end{proof}

\begin{prop}\label{prop:X}
	$X$ is integral, normal and well-formed in $\PP(h,(M+1)^{n-1},M,n)$.
\end{prop}
\begin{proof}
	The polynomials $f, G$ are primitive, it implies that $xf-G$ is irreducible as a polynomial of $x$.
	Hence $X$ is integral by Gauss lemma.
	
	The gcd of the weights after removing any one is $1$, so $\PP(h,(M+1)^{n-1},M,n)$ is well-formed.
	Let $q_0$ be any prime dividing at least two weights.
	If $q_0 \mid n$, then $q_0 \nmid M+1$, so $\mu_{q_0}$ fixed locus lies in $\{\mathbf{z}=0\}$, whose intersection with $\widehat{X}$ is $\{xv^nw=w^{n^2k+1}(v+w^{na})^n\}$ of codimension $\geq 2$ in $X$;
	if $q_0 \nmid n$, then $q_0$ can't divide both $M, M+1$, nor both $h,M$.
	So $\mu_{q_0}$ fixed locus lies in $\{v=w=0\}$, whose intersection with $\widehat{X}$ is $\{x\sum z_i^n=0\}$ of codimension $2$ in $X$.
	Therefore, $X$ is well-formed in $\PP(h,(M+1)^{n-1},M,n)$.

	On the affine cone $\widehat{X}\subset \AF^{n+2}$, any singularity $q$ must be satisfying 
	$$
	f(q)=0,\quad G(q)=0,\quad x(q)df(q)=dG(q).
	$$
	The variety $Z=(f=G=0)\subset \AF^{n+1}$ has dimension $n-1$. 
	If $z_i,v$ are not all zero at $q$, when $f(q)=0$, $df(q)\neq 0$ since $C^\circ$ is quasi-smooth. 
	Moreover, $xdf=dG$ has at most one solution $x$ for the fixed $(\mathbf{z},v)$.
	It follows that every fibre of the projection 
	$$
	\operatorname{Sing}\left(\widehat{X}\right)\cap \{t\neq 0\}\longrightarrow Z\cap \{t\neq 0\},\quad \text{where\  $t\in\{z_i,v,w\}$\ such that\ $t(q)\neq 0$}
	$$ 
	has at most one point, 
	$\dim \left( \operatorname{Sing}\left(\widehat{X}\right) \cap\{t \neq 0\}\right)  \leq n-1$.
	If $z_i,v$ are all zero at $q$,
	then $\operatorname{Sing} \left(\widehat{X}\right)\cap \{\mathbf{z}=v=0\} \subset \{\mathbf{z}=v=w=0\}$.
	Then its dimension is $1$ at most.
	As $\widehat{X}$ is a hypersurface, we obtain that $\widehat{X}$ is normal.
	Equivalently, $X$ is normal.
\end{proof}

\begin{prop}\label{prop:klt}
	Let $X^\circ=X\backslash \{p\}$.
	Forgetting $x$, we obtain a morphism $\mu:X^\circ \to \PP$, which is an isomorphism on $X^\circ\setminus \mu^{-1}(C^\circ)$.
	It satisfies that
	\begin{equation}\label{eq:aduj}
		K_{X^\circ}=\mu^*(K_\PP+C).
	\end{equation}
	Moreover, $X$ is klt.
\end{prop}
\begin{proof}
	On local covers, let $\eta$ be a coordinate volume form and let $\Omega$ be the residue form on the source hypersurface $xf-G=0$. 
	Since $\partial(xf-G)/\partial x=f$, the residue formula is $\mu^*\eta=\pm f\Omega$.
	Taking divisors and descending the equality of rational forms gives formula \eqref{eq:aduj}.
	
	The pair $(\PP,C)$ is plt near $C^\circ$ since $C^\circ$ is quasi-smooth and $C$ is well-formed.
	We have $\mu(X^\circ)\cap C^\circ \subseteq C^\circ\cap(G=0)$.	
	Since $G|_C\not\equiv 0$, the generic point of $(C^\circ)$ is not contained in $(\mu(X^\circ))$. 
	Hence the valuation $\ord_C$, which is the unique divisorial valuation with zero log discrepancy with respect to $(\PP,C)$ near $C^\circ$, has no center on $X^\circ$.
	Then $X^\circ$ is klt near $\mu^{-1}(C^\circ)$.
	The rest is isomorphic to an open subset of the weighted projective space, and toric variety is automatically klt, hence $X$ is klt.
\end{proof}

\begin{lem}\label{lem:theta/hR}
	For $\tau\in \left\{\frac{\theta}{h},\frac{\theta}{R}\right\}$, the pair $(C^\circ,\tau\divi(G))$ is lc.
\end{lem}
\begin{proof}
	By computation, we get $\tau(n^2k+1)<\frac{n-1}{n}<1$ and $\tau n<1$.
	Then we can check that $(C^\circ,\tau\divi(G))$ is klt on local orbifold covers of $C^\circ$.
	Therefore $(C^\circ,\tau\divi(G))$ is lc by $C^\circ$ is well-formed in $\PP$.
\end{proof}

\begin{lem}\label{lem:theta/d}
	Let $\sigma$ be a non-zero homogeneous section of $C^\circ$ of degree $d>0$.
	Then the pair $(C^\circ,\frac{\theta}{d}\divi(\sigma))$ is lc.
\end{lem}
\begin{proof}
	Since $C^\circ=S^\circ$ when $(\epsilon,N)=(0,M+1)$, the lemma follows from Proposition~\ref{prop:S2} since $\theta=(n-1)\frac{a}{b}<n-1$.
\end{proof}

\begin{prop}\label{prop:lc-F}
	Let $F=(f=0)\subset X$, then $(X,\theta D)$ is lc near $F$. 
\end{prop}
\begin{proof}
	We begin by proving that $(X^\circ,\frac{\theta}{R}F)$ is lc near $F\setminus \{p\}$.
	$(C^\circ,\frac{\theta}{R}\divi(G))$ is lc by Lemma~\ref{lem:theta/hR}.
	Hence $(\PP,C+\frac{\theta}{R}\divi(G))$ is lc near $C^\circ$ by inversion of adjunction \cite{Kaw07}.
	Using formula \eqref{eq:aduj}, we obtain that
	$$
	K_{X^\circ}+\frac{\theta}{R}\mu^*\divi(G)=\mu^*(K_\PP+C+\frac{\theta}{R}\divi(G)).
	$$
	It follows that $(X^\circ,\frac{\theta}{R}\mu^*\divi(G))$ is lc near $F\setminus \{p\}$.
	Moreover, $(X^\circ,\frac{\theta}{R}F)$ is lc near $F\setminus \{p\}$.

	For any effective divisor $D\sim_\QQ H_X$, write $D=\frac{1}{m}\divi(s)$ for some integer $m>0$ and $s\in H^0(X,\OO_X(m))$.
	If $f|s$, write $s=f^js_0$, then $\divi(s_0)\sim_\QQ(m-jR)H_X$. 
	Take divisor, we get 
	$$
		D=\frac{j}{m}F+\frac{1}{m}\divi(s_0)
		=\frac{jR}{m}\left( \frac{1}{R}F\right) +\frac{m-jR}{m}\left( \frac{1}{m-jR}\divi(s_0)\right) .
	$$
	When $m=jR$, the second term vanishes.
	By convexity of lc boundaries it is enough to consider $f\nmid s$.
	Write $s=\sum_{i=0}^{t}x^is_i$, where $\deg(s_i)=m-hi$ and $t\leq m/h$.
	Further, assume that $f\nmid s_i$ for every $i>0$.
	Indeed, if $f\mid s_i$, we can combine $x^is_i$ and $x^{i-1}s_{i-1}$.
	Let 
	\begin{equation}\label{eq:B}
		\widehat{s}=\sum_{i=0}^{t}G^if^{t-i}s_i\in H^0\left( \PP,\OO_{\PP}(m+tR)\right),\quad B:=\frac{1}{m}\divi_{\PP}(\widehat{s}).
	\end{equation}
	Restricting $\widehat{s}$ to $X$ and $C$ respectively, we get
	$\widehat{s}|_X=f^ts$ and $\widehat{s}|_C=G^ts_t \neq 0$.
	On the one hand, $\widehat{s}|_X=f^ts$ implies that
	\begin{equation}\label{eq:mu-B}
		\mu^*B=\frac{t}{m}F+D.
	\end{equation}
	On the other hand, $\widehat{s}|_C=G^ts_t\neq 0$ follows that $C\nsubseteq \Supp B$ and
	$$
	\theta B|_{C^\circ}=\frac{ht}{m}\left( \frac{\theta}{h}\divi_{C^\circ}(G)\right)+\frac{m-ht}{m}\left( \frac{\theta}{m-ht}\divi_{C^\circ}(s_t)\right) .
	$$
	When $m=ht$, the second term vanishes.
	Hence $(C^\circ, \theta B|_{C^\circ})$ is lc by Lemma~\ref{lem:theta/hR} and Lemma~\ref{lem:theta/d}, moreover, $(\PP,C+\theta B)$ is lc near $C^\circ$ by inversion of adjunction \cite{Kaw07}.
	Using formulas \eqref{eq:aduj} and \eqref{eq:mu-B}, 
	$$
	K_{X^\circ}+\frac{t\theta}{m}F+\theta D=\mu^*(K_\PP+C+\theta B),
	$$
	which implies that $(X^\circ,\frac{t\theta}{m}F+\theta D)$ is lc near $\mu^{-1}(C^\circ)$.
	Therefore 
	$(X,\theta D)$ is lc near $F\setminus\{p\}$ since $F\setminus\{p\}\subset \mu^{-1}(C^\circ)$.
\end{proof}

\begin{lem}
	For any $c<\theta$, $\nklt(X,cD)$ contains no isolated point.
\end{lem}
\begin{proof}
	Let $q\notin F$ be an isolated point in $\nklt(X,cD)$.
	Since $x=G/f$ near $q$, the map $\mu:X^\circ\longrightarrow \PP$ induces an isomorphism of germs
	$$
	(X,cD,q)\simeq (\PP,cB,\mu(q)),
	$$
	where $B$ in \eqref{eq:B}.
	Now $cB\sim_\QQ\frac{c(m+tR)}{m}H_{\PP}$, where $\frac{c(m+tR)}{m}\leq \frac{\theta Q}{h}$.
	Therefore $\mu(q)$ is an isolated point in $\nklt(\PP,cB)$.
	Now we have the orbifold index of $q$ is $\rho \leq M+1$ and $\kappa=\sum_{i=1}^{n-1}(M+1)+M+n=n(M+1)+n-1$, it gives 
	$$
	\kappa-\rho-\frac{c(m+tR)}{m}>\kappa-\rho-\theta Q/h>0.
	$$
	This contradicts Corollary~\ref{coro:nadel}.
\end{proof}

\begin{prop}\label{prop:theta}
	$(X,\theta D)$ is lc.
	Moreover, $\alpha(X)= \frac{\theta}{n-1}$.
\end{prop}
\begin{proof}
	By Proposition~\ref{prop:lc-F}, we have $(X,cD)$ is klt near $F$ for any $c<\theta$, that is, 
	$$
	\nklt(X,cD)\cap \Supp F=\varnothing.
	$$
	But $F$ is an ample $\QQ$-Cartier divisor on $X$, hence $\nklt(X,cD)$ contains no positive-dimensional component.
	Moreover, $(X,cD)$ is klt, that is, $(X,\theta D)$ is lc.
	It provides the lower bound $\alpha(X) \geq \theta/(n-1)$. 
	Conversely, the upper bound is achieved at $p$.
\end{proof}

\begin{proof}[Proof of Theorem~\ref{thm:main}]
	$X$ is $\QQ$-Fano by Proposition~\ref{prop:klt}, and $\alpha(X)=\theta/(n-1)$ by Proposition~\ref{prop:theta}, that is,
	$\alpha(X)=\frac{a}{b}$.
	By Lemma~\ref{lem:local} and $\delta(X)=\delta_p(X)<1$, we obtain
	$$
	\delta(X)=\delta_p(X)=\frac{n+1}{(n-1)\frac{\gamma}{M+1}+\frac{\gamma-1}{M}}<1.
	$$
	Hence $X$ is K-unstable by Theorem~\ref{thm:FL-criterion}.
\end{proof}

\end{document}